\documentclass[preprint,11pt]{elsarticle}
\usepackage{amsmath,amssymb,amsthm,booktabs}
\usepackage[hidelinks]{hyperref}
\hypersetup{pdftitle={Line-transitive linear spaces with socle PSL(2,q)},
  pdfauthor={Zhilin Zhang}}
\journal{European Journal of Combinatorics}
\newtheorem{theorem}{Theorem}[section]
\newtheorem{lemma}[theorem]{Lemma}
\newtheorem{proposition}[theorem]{Proposition}
\numberwithin{equation}{section}
\newcommand{\PSL}{\mathrm{PSL}}
\newcommand{\PGL}{\mathrm{PGL}}
\newcommand{\PGLT}{\mathrm{P\Gamma L}}
\newcommand{\PG}{\mathrm{PG}}
\newcommand{\Soc}{\operatorname{soc}}
\newcommand{\Fix}{\operatorname{Fix}}
\newcommand{\Aut}{\operatorname{Aut}}
\newcommand{\Out}{\operatorname{Out}}
\newcommand{\WBS}{\mathrm{WBS}}
\newcommand{\FF}{\mathbb F}
\newcommand{\pts}{\mathcal P}
\newcommand{\lineset}{\mathcal L}
\newcommand{\Spc}{\mathcal S}
\newcommand{\inv}{\iota}

\begin{document}
\begin{frontmatter}
\title{Line-transitive linear spaces with socle $\PSL(2,q)$}

\author{Zhilin Zhang\corref{cor}\fnref{orcid}}
\cortext[cor]{Corresponding author.}
\fntext[orcid]{ORCID \href{https://orcid.org/0000-0002-7643-7845}{0000-0002-7643-7845}.}
\ead{20241032@gdufe.edu.cn}
\affiliation{organization={School of Statistics and Data Science, Guangdong University of
Finance and Economics}, city={Guangzhou}, postcode={510320}, country={China}}

\begin{abstract}
We classify nontrivial finite linear spaces admitting a line-transitive
group $G$ with socle $L\cong\PSL(2,q)$, where $q>3$.
Every such group is flag-transitive. The only examples are the Fano
plane, the Witt--Bose--Shrikhande spaces and a $2$-$(496,4,1)$ design
with $G=\PGLT(2,32)$ and five $L$-orbits on lines.
This classification settles Camina and Praeger's problem
for groups with socle $\PSL(2,q)$
(\emph{Kourovka Notebook}, Problem~14.46).
\end{abstract}

\end{frontmatter}

\section{Introduction}

Let $\Spc=(\pts,\lineset)$ be a finite linear space, so any two
distinct points lie on a unique line. We assume that
$G\leq\Aut(\Spc)$ is transitive on lines. The lines have a common
size $k$, with $2<k<v=|\pts|$. We call $G$ \emph{flag-transitive}
if it is transitive on incident point--line pairs.

In the 1999 issue of the \emph{Kourovka Notebook}~\cite[Problem~14.46]{Kourovka},
Camina and Praeger asked which finite linear spaces admit an
almost simple automorphism group transitive on points and on
lines. We consider groups with socle $L\cong\PSL(2,q)$, $q>3$.

As noted in the 2005 remarks on this problem, Liu~\cite{Liu}
assumed that $L$ itself is line-transitive.
Gill~\cite[Theorem~1 and Section~2.3]{GillLines} gives a proof
of the classification in this case. His involution bound
(Lemma~16) excludes the parameters $(v,k)=(2080,12)$ on Liu's
list. Only the Fano plane and the Witt--Bose--Shrikhande spaces
$\WBS(q)$ remain.

Line-transitivity need not pass to the socle. The $2$-$(496,4,1)$
design constructed by Alavi, Daneshkhah, Liebeck and
Praeger~\cite[Theorem~1.1]{ADLP} and by Liang et
al.~\cite[Example~2.1]{Liang} admits the flag-transitive group
$\PGLT(2,32)$. Its $20460$ lines cannot form one orbit of
$\PSL(2,32)$, whose order is $32736$. Since the socle has index
five, it has five line orbits. This is the only exception.

\begin{theorem}\label{thm:main}
Let $G$ act line-transitively on a finite linear space $\Spc$
with $2<k<v$, and suppose that $\Soc(G)=L\cong\PSL(2,q)$,
where $q=p^f>3$ and $p$ is prime. Then $G$ is flag-transitive.
Write $b=|\lineset|$ and let $t$ count the $L$-orbits on lines.
Up to isomorphism the possibilities are as follows.
\[
\begin{array}{lccccc}
\toprule
\Spc &q & v & k & b & t\\
\midrule
\PG(2,2)&7&7&3&7&1\\
\WBS(q)&2^f,\ f\geq3&q(q-1)/2&q/2&q^2-1&1\\
\text{refinement of }\WBS(32)&32&496&4&20460&5\\
\bottomrule
\end{array}
\]
In the first row $G=L$. In the second, every group
$L\leq G\leq\PGLT(2,q)$ occurs. In the last, $G=\PGLT(2,32)$
and $L$ has five line orbits of length $4092$.
\end{theorem}

For $q=32$ the last two rows have the same point action of $L$.
Each $16$-point line of $\WBS(32)$ is replaced by the $20$ lines
of an affine plane of order four, one parallel class from each
$L$-orbit (Section~\ref{sec:examples}).

Liang et al.~\cite[Theorem~1.1]{Liang} study flag-transitive
$2$-designs with socle $L$. In even characteristic, Alavi et
al.~\cite[Lemma~3.1]{ADLP} obtain the last two rows for linear
spaces assuming flag-transitivity and the primitive action on
nonsplit torus normalisers. When $t>1$, we deduce both properties
from line-transitivity.

Every element moving an $L$-orbit on lines fixes exactly one
point. As in Gill~\cite[Lemma~26]{GillLines}, this leads to an
exceptional permutation action. On a primitive quotient of the
point action, the classification of Guralnick, M\"uller and
Saxl~\cite{GMS} restricts the stabiliser in $L$ of a class of
points. In the two dihedral cases a subgroup of rotations fixes
the class pointwise. If the class contains two distinct points,
this subgroup also fixes their join. Comparing its order with
that of a line stabiliser rules out both imprimitive cases.

\section{Normal subgroups and line orbits}\label{sec:orbits}

The lines through a point partition the other $v-1$ points
into sets of size $k-1$. Their number $r$ is therefore constant.
Counting points and flags gives
\begin{equation}\label{eq:basic}
 r(k-1)=v-1,\qquad bk=vr,\qquad
 \rho:=\frac vb=\frac kr=\frac{k(k-1)}{v-1}.
\end{equation}
The point-by-line incidence matrix $N$ satisfies
$NN^{\mathsf T}=(r-1)I+J_v$, where $J_v$ is the all-one matrix.
Thus $N$ has full row rank and $b\geq v$. The transpose
$N^{\mathsf T}$ embeds the real permutation module on points
in that on lines. The latter has a one-dimensional $G$-fixed
space, so $G$ is point-transitive.

If $b=v$, then $r=k$ and each line meets $k(r-1)=b-1$ other
lines, so $\Spc$ is a projective plane. If $b>v$, then $r\geq k+1$
and hence
\begin{equation}\label{eq:fisher}
                  v\geq k^2,\qquad 0<\rho<1.
\end{equation}

\begin{lemma}\label{lem:abelian}
Suppose $b>v$ and $N_0\trianglelefteq G$ with $G/N_0$ abelian.
Then $N_0$ is transitive on points.
\end{lemma}
\begin{proof}
The group $A$ induced by $G$ on the $N_0$-orbits on points is
abelian and transitive, hence regular. Label the orbits by the
elements of $A$, written additively, and let $c_0$ be their common
size. Suppose that $0\ne a\in A$. Each point labelled $x$ has $c_0$
partners labelled $x+a$. Since $G$ preserves label differences,
each line contains $vc_0/b=c_0\rho$ of these ordered pairs.
Thus both $c_0\rho$ and $(v-1)\rho=k(k-1)$ are integers.
As $c_0\mid v$, we have $\gcd(c_0,v-1)=1$, so $\rho$ is an
integer, contrary to~\eqref{eq:fisher}.
\end{proof}

Let $L=\Soc(G)$ as in Theorem~\ref{thm:main}. Every nontrivial
normal subgroup of $G$ contains $L$. Since $Z(L)=1$, we have
$C_G(L)=1$, and conjugation gives
\[
 L\leq G\leq\Aut(L)=\PGLT(2,q),\qquad
 \Out(L)\cong C_d\times C_f ,
\]
where $d=\gcd(2,q-1)$ and $|L|=q(q^2-1)/d$
\cite[Chapter~II, Section~8]{Huppert}. We write $D_{2a}$ for the
dihedral group of order $2a$.

Suppose that $\Spc$ is a projective plane of order $n$. Since
$G$ is point-transitive and has a component $L$, Gill's
theorem~\cite[Theorem~A]{GillPlanes} gives a Desarguesian plane
with $L\cong\PSL(3,n)$. The upper unitriangular matrices in
$\PSL(3,n)$ form a nonabelian Sylow subgroup of order $n^3$
containing an elementary abelian subgroup of order $n^2$.
In $\PSL(2,q)$ the Sylow subgroups for odd primes are abelian.
A nonabelian Sylow $2$-subgroup is dihedral, so its elementary
abelian subgroups have order at most four. Hence $n=2$, and
$|L|=168$ gives $q=7$. The full automorphism group of the Fano
plane is $\PSL(3,2)$, so $G=L$.

Henceforth $b>v$. Since $G/L$ is abelian,
Lemma~\ref{lem:abelian} gives point-transitivity of $L$.

For a point $\alpha$ and a line $\ell$, put
\[
             H=L_\alpha,\qquad D=L_\ell,\qquad K=LG_\ell .
\]
Since $L$ is point-transitive and $k<v$, we have $D<L$.
The stabiliser in $G$ of the orbit $L\ell$ is $K$, for
$g\ell\in L\ell$ precisely when $g\in LG_\ell$. As $G/L$ is
abelian, $K$ is normal in $G$. Hence $G/K$ acts regularly on
the $t$ line orbits of $L$. In particular, no element of
$G\setminus K$ fixes a line.

\begin{lemma}\label{lem:t}
The stabilisers $H,D,K$ satisfy
\begin{equation}\label{eq:t}
    t=[G:K],\qquad t\mid f,\qquad t\mid r\mid v-1,\qquad
    v=[L:H],\qquad |D|=t|H|\rho .
\end{equation}
\end{lemma}
\begin{proof}
Each $L$-orbit on lines has length $b/t$ and contributes
$bk/(tv)=r/t$ lines through each point. Hence $t\mid r$ and
$|D|=t|L|/b=t|H|\rho$.

An involution of $G$ fixes the join of any point it moves and
its image, so lies in $K$. If $G\cap\PGL(2,q)>L$, then $q$
is odd and $\PGL(2,q)\leq G$. Choose $-a$ nonsquare in $\FF_q$.
The matrix $\left(\begin{smallmatrix}0&a\\1&0\end{smallmatrix}\right)$
has scalar square and induces an involution outside $L$.
As $[\PGL(2,q):L]=2$, this puts $\PGL(2,q)$ in $K$.
In either case $G\cap\PGL(2,q)\leq K$, so
$t\mid[G:G\cap\PGL(2,q)]\mid f$.
\end{proof}

Write $\inv(Y)$ for the number of involutions in a finite group $Y$.
The involutions of $L$ form one conjugacy class. For $z$ in this
class let $b_z$ count the lines fixed setwise by $z$, and put
\[
 C=|C_L(z)|=\begin{cases}
 q &\text{if }q\text{ is even},\\
 q-1 &\text{if }q\equiv1\pmod4,\\
 q+1 &\text{if }q\equiv3\pmod4.
 \end{cases}
\]

\begin{lemma}\label{lem:bound}
For each involution $z\in L$,
\begin{equation}\label{eq:fixedlines}
     b_z=tC\frac{\inv(D)}{|D|},\qquad v-1\leq k b_z<tCk .
\end{equation}
In particular,
\begin{equation}\label{eq:invol}
 k-1\leq\frac{\inv(D)C}{|H|},\qquad
 k\leq tC,\qquad v\leq t^2C^2 .
\end{equation}
\end{lemma}
\begin{proof}
Every line stabiliser in $L$ contains $\inv(D)$ involutions,
since $G$ normalises $L$ and is transitive on lines. Counting
pairs consisting of an involution of $L$ and a line it fixes gives
\[
              \frac{|L|}{C}b_z=b\inv(D).
\]
As $b=t|L|/|D|$, this gives the formula for $b_z$ and $b_z<tC$.
Each point moved by $z$ lies on exactly one fixed line, its join
with its image. If $z$ fixes two or more points, every fixed point
also lies on a fixed line. Thus $kb_z\geq v-1$.

Substitution of $b_z=bC\inv(D)/|L|$ and~\eqref{eq:basic} gives
Gill's bound on $k-1$~\cite[Lemma~16]{GillLines}. Finally, $k^2-1\leq v-1<tCk$
forces $k\leq tC$, and then $v\leq t^2C^2$.
\end{proof}

If $t=1$, Gill~\cite[Theorem~1]{GillLines} gives $\Spc=\WBS(q)$
with $q$ even and $q\geq8$. In Sections~\ref{sec:quotient}--\ref{sec:even}
we assume $t>1$.

\section{A primitive quotient and its stabiliser}\label{sec:quotient}

By Lemma~\ref{lem:t}, $f\geq2$. For $q=4$ or $9$ we have $t=2$,
so $r$ is even and $v$ is odd. The odd divisors $v\geq9$ of $|L|$
are $15$ for $q=4$ and $9,15,45$ for $q=9$. If $v=15$, then
$k=3$ and $r=7$. If $v=9$, then $|H|=40$. The number of Sylow
$5$-subgroups of $H$ divides eight and is $1$ modulo five,
so $H$ normalises a subgroup of order five. Its normaliser in
$\PSL(2,9)$ has order ten, a contradiction. If $v=45$, then
$k\leq6$ and $k-1\mid22$, whence $k=3$. But~\eqref{eq:t} gives
$|D|=2\cdot8\cdot6/44$, which is not an integer.

\subsection{Passing to classes}

Choose a maximal subgroup $M$ of $G$ containing $G_\alpha$.
The translates of $\Delta=M\alpha$ form a partition $\Sigma$
of $\pts$, and $G$ acts primitively on $\Sigma$ with stabiliser $M$.
Put
\begin{equation}\label{eq:classes}
 J=M\cap L,\qquad c=[J:H],\qquad v_0=[L:J].
\end{equation}
Since $G=LG_\alpha$, we have $M=JG_\alpha$ and $\Delta=J\alpha$.
Thus each of the $v_0$ classes has size $c$, possibly one.
The action on $\Sigma$ is faithful, for a nontrivial kernel
would contain $L$, which is transitive on $\Sigma$.

\begin{lemma}\label{lem:coset}
Every $x\in G\setminus K$ fixes exactly one point and exactly one
class of $\Sigma$. In particular, if $x$ fixes $\alpha$, then
$C_L(x)\leq H$.
\end{lemma}
\begin{proof}
For $Y=\pts$ or $\Sigma$, transitivity of $L$ gives
\[
          \sum_{g\in L} |\Fix_Y(xg)|=|L|,
\]
since for each $y\in Y$ precisely $|L|/|Y|$ elements $g\in L$
satisfy $gy=x^{-1}y$. No element of $xL$ fixes a line, so each
fixes at most one point. The average is one, hence each fixes
one point. Each therefore fixes at least one class, and the same
average on $\Sigma$ gives equality. The centraliser $C_L(x)$
preserves the unique fixed point of $x$.
\end{proof}

Choose $x\in G\setminus K$ with $xL$ of prime-power order.
Such an element exists because some Sylow subgroup of $G/L$
has nontrivial image in $G/K$. Put $B=\langle L,x\rangle$.
The pair $(B,L)$ is \emph{exceptional} on $\Sigma$, that is,
the diagonal is their only common orbit on $\Sigma\times\Sigma$.
Indeed, if $B$ preserved the $L$-orbit of $(\Delta_1,\Delta_2)$
with $\Delta_1\ne\Delta_2$, then
$x(\Delta_1,\Delta_2)=g(\Delta_1,\Delta_2)$ for some $g\in L$.
The element $g^{-1}x\notin K$ would fix both classes, contrary
to Lemma~\ref{lem:coset}.

\begin{proposition}\label{prop:cases}
For the class stabiliser $J=L_\Delta$, one of the following holds.
\begin{enumerate}
\item[\rm (a)] $J\cong\PSL(2,Q)$, where $q=Q^s$ and $s\geq5$ is
a prime with $s\ne p$.
\item[\rm (b)] $q$ is an odd square, $J\cong D_{q-1}$ is a split
torus normaliser, and $t=2$.
\item[\rm (c)] $q=2^f$ with $f$ odd, and $J\cong D_{2(q+1)}$ is a
nonsplit torus normaliser.
\end{enumerate}
\end{proposition}
\begin{proof}
The group $G$ acts primitively on $\Sigma$ with socle $L$,
and the exceptional pair $(B,L)$ has cyclic quotient $B/L$
of prime-power order. We may therefore apply
\cite[Theorem~1.5(a),(b)]{GMS} (Theorem~3.29 in the arXiv version).
In the notation of Guralnick, M\"uller and Saxl, the groups
$A,B,G$ are our $G,B,L$, respectively, and $M\cap L=J$.

In even characteristic the two alternatives give (a) and (c).
For odd $p$ the first subfield case requires $s\nmid p(p^2-1)$,
so $s\geq5$ and $s\ne p$. The second requires both $p\mid[B:L]$
and a nontrivial image of $B$ in the diagonal factor of
$\Out(L)$. This would give $2p\mid[B:L]$. The nonsplit case
requires $p=3$, $f>1$ odd and $B=\Aut(L)$, so $[B:L]=2f$.
Neither index can be a prime power.

In the split case $q$ is an odd square. Let $\delta$ be the
homomorphism from $G$ to the diagonal factor of $\Out(L)$ given
by the determinant square class of the linear part. If
$y\in\ker\delta\setminus K$, then $y=g\sigma$ for some
$g\in L$ and some field automorphism $\sigma\notin K$.
By Lemma~\ref{lem:coset}, the stabiliser in $L$ of its unique
fixed point contains $C_L(\sigma)$ and hence $\PSL(2,p)$.
This is impossible, since a conjugate of the dihedral group
$J$ would contain $A_4$ if $p=3$ or a nonabelian simple group
if $p\geq5$. Hence $\ker\delta\leq K<G$. As the diagonal
factor has order two, $[G:K]=2$.
\end{proof}

\subsection{The subfield case}

\begin{proposition}\label{prop:subfield}
Case {\rm (a)} of Proposition~\ref{prop:cases} cannot occur.
\end{proposition}
\begin{proof}
Write $f=sh$, so $Q=p^h$. By~\eqref{eq:classes},
\[
 v_0=[L:J]=Q^{s-1}(1+Q^2+\cdots+Q^{2s-2})>Q^{3s-3}.
\]
By~\eqref{eq:invol}, $cv_0\leq t^2(q+1)^2$. Taking square
roots and dividing by $q=Q^s$ gives
\begin{equation}\label{eq:small}
 \sqrt c\,Q^{(s-3)/2}<t(1+1/q)<t+1,
 \qquad Q^{(s-3)/2}\leq t\leq sh.
\end{equation}
Here we used $t\leq f<q$ and the integrality of $Q^{(s-3)/2}$.
In particular $2^{h(s-3)/2}\leq sh$. For fixed $s\geq5$ the ratio
$2^{h(s-3)/2}/h$ is nondecreasing in $h$. This rules out $s\geq11$,
since $2^{(s-3)/2}>s$ already at $h=1$. For $s=7$ the bound
$4^h\leq7h$ forces $h=1$ and then $Q^2\leq7$ gives $Q=2$.
For $s=5$ we have $2^h\leq5h$, so $h\leq4$. As $Q\leq5h$ and
$p\ne5$, the possibilities for $(h,Q)$ are
\[
 (1,2),\ (1,3),\ (2,4),\ (2,9),\ (3,8),\ (4,16).
\]

Suppose first that $Q=2$. The subgroup $P$ of order three in
$J\cong S_3$ is characteristic in $J$ and hence normal in $M$.
Since $L$ is simple, $N_G(P)<G$ and maximality gives $M=N_G(P)$.
But $3\mid q+1$, so $P$ lies in a nonsplit torus of order $q+1$.
This torus centralises $P$, whereas $N_L(P)=J$ has order six.

We are left with $s=5$. Since $t\mid5h$ and $t\geq Q>h$, we
have $5\mid t$ and hence $cv_0\equiv1\pmod5$. For $Q=4,9,16$
we have $Q^2\equiv1\pmod5$, so the five terms in the sum for
$v_0$ give $5\mid v_0$, a contradiction.

If $Q=8$, then $t\mid15$ and $t\geq8$ force $t=15$. If $Q=3$,
then $t=5$. In both cases~\eqref{eq:small} gives $c<4$, and
$v_0\equiv1\pmod5$ forces $c=1$. If $Q=8$, then
$v_0\equiv2\pmod3$, contrary to $3\mid t\mid v_0-1$.

Finally, $Q=3$ gives $q=243$, $v=v_0=597861$ and $|H|=12$.
By~\eqref{eq:t},
\[
  |D|=\frac{60k(k-1)}{597860}=\frac{3k(k-1)}{167\cdot179}.
\]
As $k\leq\sqrt{597861}<774$, the primes $167$ and $179$ must
divide different members of the pair $k-1,k$. The four positive
multiples of $167$ below $774$ are congruent to $-12,-24,-36,-48$
modulo $179$, never to $\pm1$.
\end{proof}

\subsection{The two dihedral cases}

In Sections~\ref{sec:odd} and~\ref{sec:even} let $T$ be the cyclic
subgroup of index two in $J$, and put $R=H\cap T$. Since every
subgroup of $T$ is characteristic in $T$, we have $R\trianglelefteq J$.
As $R\leq H$, it fixes $\Delta=J\alpha$ pointwise. If $c>1$,
choose $\ell$ through two points of $\Delta$. Then $R\leq D$, so
\eqref{eq:t} gives
\begin{equation}\label{eq:kernel}
                     [D:R]=t[H:R]\rho .
\end{equation}

We use Dickson's subgroup theorem~\cite[Chapter~II, Theorem~8.27]{Huppert}
in the following form. A proper subgroup of $L$ lies in a Borel
subgroup (a point stabiliser on the projective line) or a torus
normaliser, is a subfield group $\PSL(2,u)$ or $\PGL(2,u)$ with
$q$ a proper power of $u$, or is isomorphic to $A_4,S_4$ or $A_5$.
In even characteristic any $A_4$ lies in a Borel subgroup,
$A_5\cong\PSL(2,4)$ is a subfield group and $S_4$ does not occur.
The split and nonsplit torus normalisers have orders $2(q-1)/d$
and $2(q+1)/d$, respectively.

\section{The split torus in odd characteristic}\label{sec:odd}

In case (b) of Proposition~\ref{prop:cases}, $q$ is an odd square
other than nine. Hence $q\geq25$ and $q\equiv1\pmod8$. Since
$t=2$ and $|J|=q-1$,
\begin{equation}\label{eq:odd}
 C=q-1,\quad v=cq(q+1)/2,\quad |H|=(q-1)/c,\quad
 |D|=2(q-1)\rho/c.
\end{equation}
As $2\mid v-1$, the index $c=[J:H]$ is odd. Thus $H$ contains
a reflection and $8\mid |H|$ by~\eqref{eq:odd}. It follows that
\[
         [H:R]=2,\qquad |R|=(q-1)/(2c),\qquad c\leq(q-1)/8 .
\]

\begin{lemma}\label{lem:oddcount}
If $q$ is odd and $Y\leq\PSL(2,q)$, then
$\inv(Y)\leq |Y|/2+1$.
\end{lemma}
\begin{proof}
A cyclic group has at most one involution and a dihedral group
of order $2a$ has at most $a+1$. If $Y$ lies in a Borel subgroup,
it has a normal Sylow $p$-subgroup with cyclic quotient. All
involutions lie in a single coset of this subgroup, so there are
at most $|Y|/2$ of them. The counts for $A_4,S_4,A_5$ are $3,9,15$.

For odd $u$, an involution of $\PGL(2,u)$ is determined by its
two eigenlines. The $u(u+1)/2$ pairs of rational eigenlines give
the split involutions, and the $u(u-1)/2$ conjugate pairs over
$\FF_{u^2}$ give the nonsplit ones. The two types have different
determinant square classes, so exactly one type lies in
$\PSL(2,u)$. These counts give the bound for both groups,
including $u=3$. Dickson's theorem exhausts the possibilities.
\end{proof}

\begin{proposition}\label{prop:odd}
Case {\rm (b)} of Proposition~\ref{prop:cases} cannot occur.
\end{proposition}
\begin{proof}
Suppose $c>1$. For a line joining two points of $\Delta$,
\eqref{eq:kernel} gives $[D:R]=4\rho$. Hence
$\rho\in\{1/4,1/2,3/4\}$ by~\eqref{eq:fisher}.
Lemmas~\ref{lem:bound} and~\ref{lem:oddcount} give
\[
 k-1\leq c\inv(D)\leq (q-1)\rho+c .
\]
Since $3\leq c\leq(q-1)/8$ and $q\geq25$, we obtain
\[
 \frac{k}{q}\leq\rho+\frac18+\frac1q<\rho+\frac16,\qquad
 \frac{k^2}{q^2}>\frac{\rho(v-1)}{q^2}>\frac{3\rho}{2}.
\]
But $(\rho+1/6)^2<3\rho/2$ for each of the three values of $\rho$.

Thus $c=1$. Substituting $v-1=(q-1)(q+2)/2$ gives
\begin{equation}\label{eq:oddd}
  |D|=\frac{4k(k-1)}{q+2},\qquad
  k-1\leq\inv(D)\leq |D|/2+1 .
\end{equation}
As $q+2$ is odd and $k(k-1)$ is even, $8\mid |D|$. In particular
$k(k-1)\geq2(q+2)$, so $k\geq8$. It follows that
\[
    q+2\leq\frac{2k(k-1)}{k-2}=2k+2+\frac4{k-2}.
\]
Since $4/(k-2)<1$ and $q$ is odd, $2k\geq q+1$.
Together with $\rho<1$, this gives
\[
     |D|\geq\frac{q^2-1}{q+2}>q-2,\qquad |D|<2(q-1).
\]
If $|D|=q-1$, then~\eqref{eq:oddd} places $k(k-1)$ strictly
between two successive products of consecutive integers, since
\[
 \frac{q-1}{2}\frac{q+1}{2}
 <\frac{(q-1)(q+2)}4
 <\frac{q+1}{2}\frac{q+3}{2}.
\]
Hence $q-1<|D|<2(q-1)$.

This interval excludes a split torus normaliser, and $8\nmid q+1$
excludes a nonsplit one. Of $A_4,S_4,A_5$ only $S_4$ has order
divisible by eight, and $24\leq q-1$. For a subfield group with $q=u^j$
and $j\geq3$ we have
$|\PGL(2,u)|=u^3-u<q-1$, while for $j=2$ we have $u\geq5$ and
$|\PSL(2,u)|=u(q-1)/2>2(q-1)$.

The only remaining possibility is that $D$ lies in a Borel
subgroup. The quotient of $D$ by its normal Sylow $p$-subgroup
is cyclic of order divisible by eight, and all involutions map
to the same element. Since $k\leq\sqrt v<q$,
\[
          \inv(D)\leq\frac{|D|}{8}
           =\frac{k(k-1)}{2(q+2)}<k-1,
\]
contrary to~\eqref{eq:oddd}.
\end{proof}

\section{The nonsplit torus in characteristic two}\label{sec:even}

In case (c) of Proposition~\ref{prop:cases}, $q=2^f$ with
$f\geq3$ odd, $J=D_{2(q+1)}$ and $v=cq(q-1)/2$. Since $v$
is even, both $r$ and $k-1$ are odd by~\eqref{eq:basic}.

\begin{lemma}\label{lem:full}
In case {\rm (c)}, $D$ lies in a Borel subgroup of $L$ and $H=J$.
\end{lemma}
\begin{proof}
Since $\PGL(2,q)=L$, there is a field automorphism
$\sigma\in G\setminus K$. Replacing $\alpha$ and $\Delta$ by
conjugates if necessary, we may take $\alpha$ to be the unique
fixed point of $\sigma$. By Lemma~\ref{lem:coset},
\[
             S_3\cong\PSL(2,2)\leq C_L(\sigma)\leq H .
\]
Since $H\leq J=D_{2(q+1)}$, it follows that $H$ is dihedral of
order $2a$, where $a=(q+1)/c$ is divisible by three.
By~\eqref{eq:t},
\[
                    |D|(v-1)=2ta k(k-1).
\]
As $v-1$ is odd, $4\mid |D|$. This rules out both torus normalisers.

Suppose that $D\cong\PSL(2,u)$ for $u=2^e$ with $e$ a proper
divisor of $f$. Since $4\mid |D|$ and $f$ is odd, both $e$ and
$f/e$ are at least three. Thus $f\geq9$ and $u\leq q^{1/3}$.
Now $\inv(D)=u^2-1$, so Lemma~\ref{lem:bound} gives
\[
 b_z=\frac{tq}{u},\qquad
 k-1\leq\frac{cq(u^2-1)}{2(q+1)}<\frac{c(u^2-1)}2.
\]
In particular $k\leq cu^2/2$, since $cu^2/2$ is an integer.
Using~\eqref{eq:fixedlines} we obtain
\[
 \frac{cq(q-2)}2 < v-1 \leq k b_z \leq \frac{ctqu}{2}.
\]
Cancelling $cq/2$ gives $q-2<tu\leq f\,2^{f/3}$. Yet
$2^{2f/3}>2f$ for $f\geq9$, so $f\,2^{f/3}<q/2$.

By Dickson's theorem, every line stabiliser in $L$ lies in a
Borel subgroup of order $q(q-1)$. If $c>1$, the join of two
points of $\Delta$ has stabiliser containing $R=H\cap T$
by~\eqref{eq:kernel}. This is impossible since $|R|=a\geq3$
divides $q+1$ and $\gcd(q+1,q(q-1))=1$. Thus $c=1$ and $H=J$.
\end{proof}

\subsection{The action on nonsplit torus normalisers}

By Lemma~\ref{lem:full}, $H$ is the normaliser of a nonsplit
torus. The torus is characteristic in $H$, so $N_L(H)=H$.
Thus $\alpha\mapsto L_\alpha$ is a $G$-equivariant bijection
from $\pts$ to the conjugacy class of $H$ in $L$.

For every even $q\geq8$, a nonsplit torus is determined by an
unordered pair of conjugate points in
$\PG(1,q^2)\setminus\PG(1,q)$. The orbit of such a pair has length
$|L|/(2(q+1))=q(q-1)/2$, the total number of pairs. Thus all
nonsplit torus normalisers occur as points.

\begin{lemma}\label{lem:pairs}
In this action $|L_\alpha\cap L_\beta|=2$ for distinct points
$\alpha,\beta$.
For each involution $z\in L$, the set $F_z=\Fix_{\pts}(z)$
has size $q/2$, and $C_L(z)/\langle z\rangle$ acts regularly on it.
\end{lemma}
\begin{proof}
A nonidentity element of odd order in a point stabiliser
determines the nonsplit torus by its eigenlines, and thus
determines the point. Nor can two distinct points be
fixed by two distinct involutions, since the product of the
involutions would be a nonidentity element of odd order.

There are $q^2-1$ involutions in $L$ and $q+1$ in each point
stabiliser. Counting fixed points and then pairs gives
\[
   |F_z|=\frac{v(q+1)}{q^2-1}=\frac q2,\qquad
   (q^2-1)\binom{q/2}{2}=\binom v2 .
\]
Thus every pair lies in exactly one $F_z$. The centraliser
$C_L(z)$ is elementary abelian of order $q$. Each point stabiliser
on $F_z$ has order $2(q+1)$, so its intersection with $C_L(z)$
is $\langle z\rangle$. This proves regularity of the quotient.
\end{proof}

Taking the sets $F_z$ as lines gives the involution model of
$\WBS(q)$~\cite[Theorem~1]{GillLines}. Incidence is simply
membership of an involution in a torus normaliser, so field
automorphisms preserve it. Since $L$ is transitive on involutions
and $C_L(z)$ is transitive on $F_z$, $L$ is flag-transitive.

\subsection{The lines of the refinement}

\begin{proposition}\label{prop:refinement}
In case {\rm (c)} we have $q=32$, $k=4$ and $t=5$. Each line
$\ell$ of $\Spc$ is an affine plane over $\FF_2$ in a unique
$F_z$, and $D=L_\ell$ acts transitively on $\ell$.
\end{proposition}
\begin{proof}
Fix $\beta\in\ell$. By Lemma~\ref{lem:full}, $D$ lies in a Borel
subgroup and $|L_\beta|=2(q+1)$. Thus
\[
             |D_\beta|\mid\gcd(q(q-1),2(q+1))=2.
\]
For each $\gamma\in\ell\setminus\{\beta\}$, the unique involution
fixing $\beta$ and $\gamma$ stabilises their join. It belongs to
$D_\beta$, so it is the same involution $z$ for every $\gamma$.
Hence $\ell\subseteq F_z$ and $\langle z\rangle=D_\beta$ is
the pointwise stabiliser of $\ell$ in $L$. This subgroup is normal
in $D$ and has order two, so $D\leq C_L(z)$.

For each such $\gamma$, the translation of $F_z$ taking $\beta$
to $\gamma$ interchanges them, since $C_L(z)/\langle z\rangle$
is elementary abelian. Any lift to $C_L(z)$ preserves their join.
It follows that $D$ is transitive on $\ell$ and
\begin{equation}\label{eq:even}
        2k=|D|=t|H|\rho=\frac{4t k(k-1)}{q-2}.
\end{equation}
Choosing an origin on $F_z$ identifies $\ell$ with a coset of
$D/\langle z\rangle$. Write $k=2^j$ with $j\geq2$.
Equation~\eqref{eq:even} becomes
\begin{equation}\label{eq:quotient}
             t=\frac{2^{f-1}-1}{2^j-1}.
\end{equation}
Since $\gcd(2^a-1,2^b-1)=2^{\gcd(a,b)}-1$, equation~\eqref{eq:quotient}
implies $j\mid f-1$. As $t>1$, this divisor is proper. Hence
$j\leq(f-1)/2$ and
\[
                 f\geq t\geq 2^{(f-1)/2}+1.
\]
This fails for odd $f\geq7$, and $f=3$ admits no such $j\geq2$.
Thus $f=5$, $j=2$ and $t=5$.
\end{proof}

\section{The design on 496 points}\label{sec:examples}

Since $5=t\mid[G:L]\mid5$, we have $G=\PGLT(2,32)$.
Lemma~\ref{lem:full} gives $H=J$ and hence $G_\alpha=M$, so the
point action is primitive. Here $G_\alpha=N_G(H)$, $H=D_{66}$
and $[G_\alpha:H]=5$. By Proposition~\ref{prop:refinement} the
line stabiliser is transitive on the points of its line.
Thus $G$ is flag-transitive, and the design is the one in
Alavi et al.~\cite[Theorem~1.1]{ADLP}. To identify the five line
orbits of $L$, we recover the spread of
Liang et al.~\cite[Example~2.1]{Liang} on a single $F_z$.

Take $z\colon x\mapsto x+1$ on the projective line. Its centraliser
in $L$ consists of the translations $x\mapsto x+a$, and the field
automorphism $\sigma\colon x\mapsto x^2$ centralises $z$. Hence
\[
 C_G(z)=C_L(z)\rtimes\langle\sigma\rangle,\qquad
 V=C_L(z)/\langle z\rangle\cong(\FF_{32}/\FF_2,+).
\]
The group $V$ acts regularly on $F_z$ by Lemma~\ref{lem:pairs}.
Since $5\nmid16$, we may choose a fixed point of $\sigma$ as
origin. Its action on $V$ is given by
$A\colon a+\FF_2\mapsto a^2+\FF_2$. If $a+\FF_2$ is fixed, then
$a^2+a\in\FF_2$, whence $a^4=a$ and $a\in\FF_2$. Thus $A$ has
no nonzero fixed vector. Since $A^5=I$ and $2$ has order four
modulo $5$, its minimal polynomial is the irreducible polynomial
$X^4+X^3+X^2+X+1$.

\begin{lemma}\label{lem:spread}
There is a unique $A$-invariant collection of two-dimensional
binary subspaces whose nonzero vectors partition $V\setminus\{0\}$.
Under the identification of $V$ with $\FF_{16}$ given by $A$,
this spread consists of the five $\FF_4$-lines.
\end{lemma}
\begin{proof}
Since $\FF_2[A]\cong\FF_{16}$, we may identify $V$ with
$\FF_{16}$ and $A$ with multiplication by an element of order
five. This cycles the five $\FF_4$-lines.

The nonzero vectors form three orbits of length five under
$\langle A\rangle$. The sum of each orbit is fixed by $A$ and
hence zero. No three vectors of one orbit can sum to zero,
since the other two would then be equal. A binary plane therefore
contains at most one pair of nonzero vectors from the same orbit.
The $3\binom52=30$ such pairs span $30$ distinct planes.

If a plane $U$ contains $u$ and $A^iu$, with $u\ne0$ and
$1\leq i\leq4$, then $U$ and $A^iU$ both contain $A^iu$.
In an invariant spread they would coincide, contrary to
irreducibility since $\langle A^i\rangle=\langle A\rangle$.
This rules out $30$ of the $15\cdot14/(3\cdot2)=35$ planes,
leaving exactly the five $\FF_4$-lines.
\end{proof}

By Proposition~\ref{prop:refinement} the lines through the origin
contained in $F_z$ are binary planes. Every other point of $F_z$
lies in just one of them, since it shares the unique involution
$z$ with the origin. These planes form an $A$-invariant spread.
By Lemma~\ref{lem:spread}, their translates are precisely the
$20$ lines of $\mathrm{AG}(2,4)$.

Conversely, transport this affine plane to each $F_{z'}$ by
conjugation in $G$. The result is independent of the conjugating
element since $C_G(z)$ preserves the plane. Every pair of points
lies in a unique $F_{z'}$ and has a unique join there.
The translations in $C_L(z)$ act transitively on each parallel
class, while $\sigma$ cycles the five classes. Translations along
a line are transitive on its points, so $G$ is flag-transitive.

Each line determines $z$ uniquely. Two lines in $F_z$ are therefore
$L$-conjugate if and only if they are $C_L(z)$-conjugate, or
equivalently, parallel. Since $L$ is transitive on the $32^2-1$
involutions, each parallel class extends to a line orbit of
length $4(32^2-1)=4092$. The quotient $G/L$ acts regularly on the five
orbits.

\begin{proof}[{\bf Proof of Theorem~\ref{thm:main}}]
For a projective plane, Section~\ref{sec:orbits} gives the Fano
plane with its flag-transitive group $\PSL(3,2)$. If $b>v$
and $t=1$, Gill's theorem gives $\WBS(q)$. Its involution model
in Section~\ref{sec:even} admits every group in the second row,
and $L$ itself is flag-transitive.

Suppose $t>1$. After the exclusions of $q=4,9$ in
Section~\ref{sec:quotient}, Propositions~\ref{prop:cases},
\ref{prop:subfield} and~\ref{prop:odd} leave only case~{\rm (c)}.
Proposition~\ref{prop:refinement} gives $q=32$, $k=4$ and $t=5$.
The construction above gives the unique design and the group
in the last row.
\end{proof}

\section*{Acknowledgements}
This work was supported by the National Natural Science Foundation
of China (Grant No.~12001204).

\section*{Declaration of generative AI and AI-assisted technologies}
In preparing this manuscript, the authors used OpenAI Codex to assist with checking the proof and references and with revising the exposition.


\begin{thebibliography}{9}
\small
\setlength{\itemsep}{4pt}
\raggedright

\bibitem{ADLP}
S.H. Alavi, A. Daneshkhah, M.W. Liebeck, C.E. Praeger,
\href{https://doi.org/10.1515/jgth-2026-0206}{A new flag-transitive
linear space}, J. Group Theory, published online 26 November 2026,
doi:10.1515/jgth-2026-0206.

\bibitem{GillLines}
N. Gill, \href{https://arxiv.org/abs/math/0603293}{$\PSL(3,q)$ and
line-transitive linear spaces}, Beitr. Algebra Geom., 48 (2007):
591--620.

\bibitem{GillPlanes}
N. Gill, \href{https://doi.org/10.1515/ADVGEOM.2007.030}{Transitive
projective planes}, Adv. Geom., 7 (2007): 475--528.

\bibitem{GMS}
R.M. Guralnick, P. M\"uller, J. Saxl,
\href{https://doi.org/10.1090/memo/0773}{The rational function
analogue of a question of Schur and exceptionality of permutation
representations}, Mem. Amer. Math. Soc., 162 (2003): 1--79 (no.~773).
\href{https://arxiv.org/abs/math/0201069}{arXiv:math/0201069}.

\bibitem{Huppert}
B. Huppert, \href{https://doi.org/10.1007/978-3-642-64981-3}{Endliche
Gruppen I}, Grundlehren der mathematischen Wissenschaften, vol.~134,
Springer, Berlin, 1967.

\bibitem{Kourovka}
E.I. Khukhro, V.D. Mazurov (Eds.),
\href{https://arxiv.org/abs/1401.0300v51}{Unsolved Problems in Group
Theory. The Kourovka Notebook}, 21st ed., Sobolev Institute of
Mathematics, Novosibirsk, 2026, p.~80 (Problem~14.46).

\bibitem{Liang}
H. Liang, M. Galici, Z. Liu, F. Martinovi\'c, A. Montinaro, E. Romano,
\href{https://arxiv.org/abs/2607.05067}{$2$-designs admitting a
flag-transitive automorphism group with socle $\PSL(2,q)$},
arXiv:2607.05067 (2026).

\bibitem{Liu}
W. Liu, \href{https://doi.org/10.1016/S0097-3165(03)00013-X}{Finite
linear spaces admitting a two-dimensional projective linear group},
J. Combin. Theory Ser. A, 103 (2003): 209--222.

\end{thebibliography}
\end{document}